\documentclass[11pt,a4paper]{article}
\usepackage[margin=1.05in]{geometry}
\usepackage{amsmath,amssymb,amsthm}
\numberwithin{equation}{section}
\usepackage[round]{natbib}
\usepackage{xcolor}
\usepackage[colorlinks=true,linkcolor=blue!50!black,citecolor=blue!50!black,urlcolor=blue!50!black]{hyperref}
\usepackage{listings}
\lstdefinestyle{lean}{
  basicstyle=\ttfamily\footnotesize, columns=fullflexible, keepspaces=true,
  breaklines=true, xleftmargin=1.5em,
  literate={Ω}{{$\Omega$}}1 {ℝ}{{$\mathbb{R}$}}1 {ℕ}{{$\mathbb{N}$}}1
           {→}{{$\to$}}1 {∀}{{$\forall$}}1 {ψ}{{$\psi$}}1 {θ}{{$\theta$}}1
           {μ}{{$\mu$}}1 {ν}{{$\nu$}}1 {ℙ}{{$\mathbb{P}$}}1 {≤}{{$\le$}}1
           {∈}{{$\in$}}1 {ε}{{$\varepsilon$}}1 {⧸}{{$/$}}1 {↔}{{$\leftrightarrow$}}1
           {·}{{$\cdot$}}1 {σ}{{$\sigma$}}1 {₀}{{$_0$}}1 {⁻¹}{{$^{-1}$}}2
           {√}{{$\surd$}}1 {⊆}{{$\subseteq$}}1 {ω}{{$\omega$}}1}
\newtheorem{theorem}{Theorem}
\newtheorem{proposition}{Proposition}
\newtheorem{lemma}{Lemma}

\theoremstyle{definition}

\theoremstyle{remark}

\newcommand{\OP}{\mathcal{O}_P}
\newcommand{\oP}{o_P}
\newcommand{\R}{\mathbb{R}}
\newcommand{\N}{\mathbb{N}}
\newcommand{\E}{\mathbb{E}}
\newcommand{\Prob}{\mathbb{P}}

\title{Stochastic order symbols form a ring that Lean verifies}
\author{Carlos Garc\'ia Meixide\\[2pt]
  {\normalsize Instituto de Ciencias Matem\'aticas (CSIC)} \\ {\normalsize Departamento de Matemáticas, Universidad Autónoma de Madrid}}
\date{}

\begin{document}
\maketitle

\begin{abstract}
The calculus of stochastic order symbols is used on nearly every page of
asymptotic statistics, yet it is invariably presented as a list of conveniences.
We observe that it is the closure structure of an algebraic object: the
stochastically bounded sequences form a commutative ring, the sequences
vanishing in probability form an ideal of that ring, and every asymptotic
equality between stochastically bounded sequences is an equality in the
quotient ring. We then report what happened when this observation, and a
standard application, asymptotic linearity of M-estimators as proved in a set
of lecture notes on empirical process theory, were verified in the proof
assistant Lean 4. We further show that risk bounds for finite samples are statements
of membership in rate classes, which for positive rates are principal ideals,
so that arguments composing such bounds, including the product rate condition
of double machine learning, reduce to ideal arithmetic. In the formal
development the closure rules are proved once, and the asymptotic arguments
become chains of these rules. The complete
development (approximately 1,700 lines, no unproved assertions) is publicly
available.
\end{abstract}


\section{The calculus is a quotient ring}\label{sec:ring}

Let $(\Omega,\mathcal A,\Prob)$ be a probability space, fixed throughout, and
consider sequences $X=(X_n)_{n\in\N}$ of real random variables on it. Recall the
two standard order symbols. The sequence $X$ is \emph{uniformly tight}, or
\emph{stochastically bounded}, written $X\in\OP(1)$, if for every
$\varepsilon>0$ there exist $M>0$ and $N$ such that
$\Prob(|X_n|>M)\le\varepsilon$ for all $n\ge N$; and $X\in\oP(1)$ if
$X_n\to0$ in probability. Every asymptotic argument in statistics leans on the
associated calculus,
\begin{equation}\label{eq:rules}
\OP(1)+\OP(1)=\OP(1),\quad
\OP(1)\,\OP(1)=\OP(1),\quad
\oP(1)+\oP(1)=\oP(1),\quad
\OP(1)\,\oP(1)=\oP(1),
\end{equation}
learned once and thereafter applied silently. The starting point of this note is
that \eqref{eq:rules} is not a list of four facts. Writing $A$ for the set of
uniformly tight sequences and $I$ for the set of sequences vanishing in
probability, the four rules say, in order: $A$ is closed under addition; $A$ is
closed under multiplication; $I$ is an additive subgroup; and $I$ absorbs
multiplication by $A$. That is:

\begin{proposition}\label{prop:ring}
Under coordinatewise operations, $A$ is a commutative ring with identity
$(1,1,\dots)$, and $I$ is a proper ideal of $A$. Consequently the quotient $A/I$
is a commutative ring, and for $X,Y\in A$,
\[
X_n \;=\; Y_n+\oP(1)
\qquad\Longleftrightarrow\qquad
[X]\;=\;[Y]\ \text{ in }A/I .
\]
The ideal $I$ is not prime: the sequences $(1,0,1,0,\dots)$ and
$(0,1,0,1,\dots)$ lie outside $I$ while their product is $0$.
\end{proposition}

The proof is elementary and short, and we give the part that carries all the
weight. Every closure property in \eqref{eq:rules} is an instance of a single
observation: a \emph{pointwise} implication between bounds becomes a
\emph{probabilistic} one by the union bound. If $f,g,h$ are random variables and
$a,b,c$ constants such that $|f|\le a$ and $|g|\le b$ together imply $|h|\le c$
pointwise, then
\begin{equation}\label{eq:union}
\Prob(|h|>c)\;\le\;\Prob(|f|>a)+\Prob(|g|>b).
\end{equation}
The first rule of \eqref{eq:rules} is \eqref{eq:union} with the triangle
inequality at thresholds $(M_1,M_2,M_1+M_2)$; the second with
submultiplicativity at $(M_1,M_2,M_1M_2)$; the third at
$(\delta/2,\delta/2,\delta)$; and absorption, the rule that will matter
below, at $(M,\delta/M,\delta)$: given $\varepsilon>0$, pick $M$ and $N_1$ with
$\Prob(|X_n|>M)\le\varepsilon/2$ for $n\ge N_1$, then $N_2$ with
$\Prob(|Y_n|>\delta/M)\le\varepsilon/2$ for $n\ge N_2$, and conclude
$\Prob(|X_nY_n|>\delta)\le\varepsilon$ for $n\ge N_1\vee N_2$. No measurability
conditions are needed at any point of this proof (Section~\ref{sec:lean}). The ring
axioms themselves (associativity, distributivity, and so on) hold coordinatewise
and require no probability at all.

The elements of $A$ are sequences of functions on $\Omega$, not of equivalence
classes of sequences equal almost surely, so two sequences that agree almost surely
are distinct elements of $A$. Nothing depends on this choice. If $X_n=X'_n$
almost surely for every $n$, then $\Prob(|X_n-X'_n|>\delta)=0$ for all $n$ and
$\delta$, so $X-X'\in I$ and $[X]=[X']$ in $A/I$; the same holds when $X$ and
$X'$ differ in finitely many indices. The quotient therefore makes both of these
identifications, and every property used below
(membership in $A$, membership in $I$, equality in $A/I$) depends on a sequence
only through probabilities of events, so it is unchanged when the sequence is
modified on null sets. Working with functions rather than
classes is what lets $A$ inherit its ring structure from the ring of all
sequences without any measurability requirement (Section~\ref{sec:lean}).

Two further remarks position the structure. First, $A$ is defined through
\emph{asymptotic} tightness (``for some $N$''), the form in which the symbol is
used; requiring the bound for every $n$ would also give a ring, by the same
union bound, and for measurable real random variables the two notions
coincide, since finitely many indices never affect tightness (for
nonmeasurable maps read under outer probability they can differ). Second, rates embed
naturally: for a deterministic sequence $R\in A$ with $R_n>0$, the set
$\OP(R)=\{Y_nR_n: Y\in A\}$ is the principal ideal generated by $R$, and
$\oP(R)=\{Y_nR_n: Y\in I\}$ satisfies
$\oP(R)\subseteq \oP(1)$, a containment that is one line once absorption is
available, and that we exploit in Section~\ref{sec:rates}.

Its value is organizational: the rule
$\OP(1)\,\oP(1)=\oP(1)$ is precisely the step at which, in an informal proof, a
remainder term is declared negligible, usually in a subordinate clause. In the
quotient ring that step is the statement $A\cdot I\subseteq I$, which either
applies or does not.

\section{Machine verification}\label{sec:lean}

We formalized Proposition~\ref{prop:ring} and the application below in Lean~4,
on top of Mathlib, the library built by its community of formalized mathematics
\citep{mathlib2020,lean4}. For readers who have not used a proof assistant: one
states definitions and theorems in a formal language, supplies proofs
interactively, and the system certifies each inference down to the axioms of the
underlying type theory. A statement accepted by the checker admits no hidden
step; in particular there is no analogue of ``clearly'' or of an unquantified
remainder.

Two design points are worth recording, because they explain why the
formalization is short (approximately 1{,}700 lines for everything reported
here). First, Mathlib already knows that the ambient set of \emph{all} sequences
of random variables is a commutative ring under coordinatewise operations; so
$A$ is introduced not as a new algebraic object but as a \emph{subring} of it,
and $I$ as an ideal, after which the quotient and its ring structure come for
free. All that requires proof is closure, that is, exactly the four rules
\eqref{eq:rules}. The declarations read, with the remaining closure fields
elided,
\begin{lstlisting}
def OP1 (Ω) [MeasureSpace Ω] : Subring (ℕ → Ω → ℝ) where
  carrier  := {X | IsBigOP X}
  add_mem' := IsBigOP.add     -- O_P(1) + O_P(1) = O_P(1)
  mul_mem' := IsBigOP.mul     -- O_P(1) · O_P(1) = O_P(1)
  ...
def oP1 (Ω) [MeasureSpace Ω] : Ideal (OP1 Ω) where
  carrier   := {X | IsLittleOP X}
  add_mem'  := fun hx hy => IsLittleOP.add hx hy           -- Slutsky
  smul_mem' := fun c _ hx => IsLittleOP.bigOP_mul c.2 hx   -- absorption
\end{lstlisting}
The subring and the ideal certify that the calculus has this structure; the
asymptotic arguments that follow are then written with its closure rules, each
proved once and invoked by name (for instance \texttt{IsLittleOP.bigOP\_mul} for
absorption), rather than with fresh estimates of probabilities. They work
with these rules directly and do not compute in the quotient ring.
Second, the ring, the ideal and the M-estimator theorem below carry no
measurability hypotheses. In Mathlib a measure is defined on all subsets (as an
outer measure), and monotonicity and countable subadditivity (all that
\eqref{eq:union} needs) hold unconditionally. For a nonmeasurable map,
$\Prob(|X_n|>M)$ is then the outer probability, the infimum of the probabilities
of measurable supersets, so the order symbols are read in the sense of outer
probability customary in empirical process theory; the side conditions are absorbed by
that convention rather than suppressed. Measurability does enter, as it must,
in the bridges to the results of Mathlib on laws (Prokhorov's theorem, the law of
large numbers and the central limit theorem), which are stated for
(almost everywhere) measurable random variables.

The development contains no unproved assertions (in Lean terms, no
\texttt{sorry}), and each theorem reported here has been checked to depend only
on the three standard axioms of Lean's classical foundation. Code, with a
browsable index, is at \url{https://github.com/meixide/tightness-ring}.

\section{An M-estimator proof, reexamined}\label{sec:gap}

We now turn to the application, and to the finding that motivates this note.
Let $Z_1,Z_2,\dots$ be i.i.d.\ observations with common law $P$, let
$\{\psi_\theta:\theta\in\Theta\subseteq\R\}$ be a family of score functions, and
write $P_n$ for the empirical measure, $Pg=\int g\,dP$, and
$\nu_n(g)=\sqrt n\,(P_n-P)g$ for the empirical process. Population means are
taken of integrable functions only: in the formal development $Pg$ is a
Bochner integral, which is zero when $g$ is not integrable, so hypotheses such
as $P\psi_{\theta_0}=0$ carry their intended meaning for integrable scores,
which we assume throughout. This restriction belongs to the reading on paper:
the formal statements carry no integrability hypothesis. The estimator
$\hat\theta_n$ minimizes $P_n\gamma_\theta$ for a loss $\gamma_\theta$ and is
assumed consistent for $\theta_0$, an interior point of $\Theta$ that minimizes
$P\gamma_\theta$; with $\psi_\theta$ the derivative of $\gamma_\theta$ in
$\theta$, this gives $P\psi_{\theta_0}=0$, and $\hat\theta_n$ eventually solves
the estimating equation $P_n\psi_{\hat\theta_n}=0$.
\citet[Lemma~10.2.1]{vdG2022} proves
that, under her conditions (a) (differentiability of
$\theta\mapsto\gamma_\theta$ with derivative $\psi_\theta$ near $\theta_0$),
(b) (differentiability of $\theta\mapsto P\psi_\theta$ at $\theta_0$ with
derivative $V$), and (c) (asymptotic continuity of $\nu_n$ at $\psi_{\theta_0}$
over $\{\psi_\theta:|\theta-\theta_0|<\epsilon\}$, together with
$\|\psi_\theta-\psi_{\theta_0}\|\to0$ as $\theta\to\theta_0$; we use it only
through its consequence
$\nu_n(\psi_{\hat\theta_n})-\nu_n(\psi_{\theta_0})=\oP(1)$ for consistent
$\hat\theta_n$), the estimator is asymptotically linear:
\begin{equation}\label{eq:al}
\sqrt n\,(\hat\theta_n-\theta_0)\;=\;-V^{-1}\nu_n(\psi_{\theta_0})+\oP(1),
\end{equation}
whence $\sqrt n(\hat\theta_n-\theta_0)\rightsquigarrow N(0,V^{-2}P\psi_{\theta_0}^2)$
by the central limit theorem. The source states the lemma for
$\Theta\subseteq\R^r$ with $V$ positive definite; we treat the scalar case,
where only $V\neq0$ is needed, and the step at issue below is the same in every
dimension. The proof in the source is five lines. Rewriting the
score equation and applying (c) and (b) in turn, it reaches
\begin{equation}\label{eq:vdgstep}
0\;=\;\oP(n^{-1/2})\;+\;V(\hat\theta_n-\theta_0)\;+\;o(|\hat\theta_n-\theta_0|)
\;+\;P_n\psi_{\theta_0},
\end{equation}
after which the text states that this yields \eqref{eq:al}, and the proof ends.

When we formalized this argument, the proof assistant declined the final step,
and examination shows that it is right to do so. Extracting \eqref{eq:al} from
\eqref{eq:vdgstep} requires absorbing the term $o(|\hat\theta_n-\theta_0|)$
into $\oP(n^{-1/2})$; the absorption rule justifies that step once
$\sqrt n(\hat\theta_n-\theta_0)=\OP(1)$ is available. But consistency at rate $\sqrt n$ is not among
the hypotheses of the lemma, and nothing in its proof establishes it: it is,
indeed, part of what \eqref{eq:al} asserts.

We wish to state the finding with precision, because it is a claim about
another author's text and it is easy to overstate. The hypotheses are not at
fault: they do imply the rate, as Section~\ref{sec:repair} shows, and the
missing step is short; the standard treatment of Z-estimators takes it
explicitly before linearizing \citep[proof of Theorem~5.21]{vdV1998}. Nor is
the rate absent from the source.
Section~10.4 of \citet{vdG2022} introduces conditions (aa)--(cc), phrased in
terms of the loss $\gamma_\theta$ rather than the score and described there as
a relaxation of (a)--(c), and the proof of its Lemma~10.4.1 derives
$|\hat\theta_n-\theta_0|=\OP(1/\sqrt n)$ from the optimality inequality
$P_n(\gamma_{\hat\theta_n}-\gamma_{\theta_0})\le0$. What is missing is
narrower: the proof of Lemma~10.2.1, as written, uses a rate that it does not
derive, and the text does not indicate where the rate comes from. In this
sense, and only in this sense, the proof does not stand on its own. 

\section{An alternative proof, with the rate derived}\label{sec:repair}

The omitted step can be supplied from within, from the conditions
(b) and (c) on the score and without the argument based on the loss of Section~10.4, and supplying it
is where the ring structure earns its keep. The only analytic ingredient beyond
the ring is the following elementary lemma.

\begin{lemma}\label{lem:rate}
Let $X,Y,u$ be sequences of random variables and $V\neq0$ a constant with
$Y_n=X_n\,(V+u_n)$ for all $n$. If $Y\in\OP(1)$ and $u\in\oP(1)$, then
$X\in\OP(1)$.
\end{lemma}

\begin{proof}
On the event $\{|u_n|\le|V|/2\}$ one has $|V+u_n|\ge|V|/2$, hence
$|X_n|\,|V|/2\le|Y_n|$. Therefore, for any $M>0$,
\[
\bigl\{|X_n|>2M/|V|\bigr\}\;\subseteq\;\bigl\{|Y_n|>M\bigr\}\,\cup\,
\bigl\{|u_n|>|V|/2\bigr\},
\]
and the union bound together with the hypotheses makes the right side eventually
smaller than any prescribed $\varepsilon$, for suitable $M$.
\end{proof}

Note what the lemma avoids: one is tempted to divide by $V+u_n$, which may
vanish with small but positive probability; the set inclusion sidesteps the
division entirely. The lemma is not new in substance: in the proof of
\citet[Theorem~5.21]{vdV1998}, invertibility of $V$ gives
$\sqrt n\|\hat\theta_n-\theta_0\|\le\OP(1)+\oP(\sqrt n\|\hat\theta_n-\theta_0\|)$,
from which $\sqrt n$-consistency is concluded in a sentence; Lemma~\ref{lem:rate}
is the content of that sentence, stated as a closure property of $A$. What is
new is its isolation as the single analytic obligation, beyond the ring, that
the passage from the hypotheses of Theorem~\ref{thm:main} to its conclusion
incurs. We can now state the result as proved (and checked by machine).
Condition (b), evaluated along the consistent sequence $\hat\theta_n$, takes the
form
\begin{equation}\label{eq:bform}
P\psi_{\hat\theta_n}-P\psi_{\theta_0}
=V(\hat\theta_n-\theta_0)+r_n\,|\hat\theta_n-\theta_0|,
\qquad r=(r_n)\in\oP(1),
\end{equation}
the passage from the deterministic $o(|\theta-\theta_0|)$ of (b) to
$r\in\oP(1)$ being exactly where consistency of $\hat\theta_n$ enters. This
passage, like the reduction of (c) to its consequence above, is standard and is
carried out on paper; the formal development starts from \eqref{eq:bform}.
It also assumes the estimating equation $P_n\psi_{\hat\theta_n}=0$ for every $n$
and every outcome, whereas in the source it holds only eventually; replacing
it by an equation holding with probability tending to one is routine and is not
formalized.

\begin{theorem}\label{thm:main}
Assume the score equation $P_n\psi_{\hat\theta_n}=0$, the normalization
$P\psi_{\theta_0}=0$, condition \textup{(b)} in the form \eqref{eq:bform} with
$V\neq0$, condition \textup{(c)}, and
$\nu_n(\psi_{\theta_0})\in\OP(1)$. Then
$\sqrt n(\hat\theta_n-\theta_0)\in\OP(1)$, and \eqref{eq:al} holds.
\end{theorem}

\begin{proof}[Proof (sketch; the full formal proof is in the repository)]
Let $\sigma_n=1$ if $\hat\theta_n\ge\theta_0$ and $\sigma_n=-1$ otherwise, so
that $|\hat\theta_n-\theta_0|=\sigma_n(\hat\theta_n-\theta_0)$, and
$u_n=r_n\sigma_n$; since $(\sigma_n)$ is bounded it lies in $A$, and
$u\in\oP(1)$ by absorption \textup{(first use)}. Then \eqref{eq:bform} becomes
the exact factorization
\[
\sqrt n\,P\psi_{\hat\theta_n}
=\sqrt n\,(\hat\theta_n-\theta_0)\,\bigl(V+u_n\bigr).
\]
The score equation and (c) give
$\sqrt n\,P\psi_{\hat\theta_n}+\nu_n(\psi_{\theta_0})\in\oP(1)$; combined with
$\nu_n(\psi_{\theta_0})\in\OP(1)$ this puts $\sqrt n\,P\psi_{\hat\theta_n}$ in
$A$, and Lemma~\ref{lem:rate} \emph{derives}
$\sqrt n(\hat\theta_n-\theta_0)\in\OP(1)$. Absorption \textup{(second use)} now
kills the cross term
$\sqrt n(\hat\theta_n-\theta_0)\,u_n\in A\cdot I\subseteq I$, so
$V\sqrt n(\hat\theta_n-\theta_0)+\nu_n(\psi_{\theta_0})\in\oP(1)$, and dividing
by the constant $V$ gives \eqref{eq:al}.
\end{proof}

The three steps of this proof that use the closure rules of $A$ and $I$ appear
in the formal proof as follows (abridged from \texttt{MEstimator.lean}; $\sigma$ abbreviates the
sign of $\hat\theta_n-\theta_0$, written out in full in the source, and the
bookkeeping steps are omitted).
\begin{lstlisting}[frame=single,framesep=6pt,xleftmargin=6pt,xrightmargin=6pt]
-- first use of absorption: u = r·σ lies in I, since σ ∈ A
have hu : IsLittleOP (fun n ω => r n ω * σ n ω) :=
  IsLittleOP.mul_bigOP hb hσ
-- the rate, derived: √n Pψ = √n(θ - θ₀)·(V + u) with √n Pψ ∈ A, u ∈ I
have hroot : IsBigOP (fun n ω => Real.sqrt n * (θ n ω - θ₀)) :=
  isBigOP_of_mul_add_littleOP hV hS hu hfac
-- second use of absorption: A · I ⊆ I removes the remainder
have hcross : IsLittleOP
    (fun n ω => (Real.sqrt n * (θ n ω - θ₀)) * (r n ω * σ n ω)) :=
  IsLittleOP.bigOP_mul hroot hu
\end{lstlisting}

Three comments. First, given its hypotheses, the analytic content of the argument consists of
the union bound \eqref{eq:union}, Lemma~\ref{lem:rate}, and \emph{two}
applications of $A\cdot I\subseteq I$; everything else is bookkeeping in the
ring $A$. We regard this concentration of content as the substantive payoff of
Proposition~\ref{prop:ring}: the reframing does not shorten the original proof
so much as expose which of its steps carry obligations. Second, the hypothesis
$\nu_n(\psi_{\theta_0})\in\OP(1)$ is discharged, in the formal development, for
i.i.d.\ observations with $P\psi_{\theta_0}^2<\infty$, from Mathlib's central
limit theorem via Prokhorov's theorem (a sequence of laws
converging weakly is, together with its limit, relatively compact, hence tight);
the formalization also shows that, for sequences measurable almost everywhere,
tightness of the family of laws $\{\mathcal L(X_n)\}$ implies $X\in\OP(1)$, and
it characterizes $\OP(1)$ by compact sets: $X\in\OP(1)$ if and only if for
every $\varepsilon>0$ some compact $K$ has $\Prob(X_n\notin K)\le\varepsilon$
for all large $n$. Third, vacuity is a real hazard in formal
work: a theorem whose hypotheses are contradictory verifies without complaint.
We therefore instantiated Theorem~\ref{thm:main} for squared error loss, where
$\psi_\theta(z)=\theta-z$ and $\hat\theta_n$ is the sample mean, and verified
within that declaration every hypothesis except
$\nu_n(\psi_{\theta_0})\in\OP(1)$, which is left as an input there and is the
one supplied, under i.i.d.\ sampling with finite variance, by the central limit
theorem bridge just described.

Condition (c) itself, often the hardest hypothesis to verify in practice, is in
the formal development reduced to a bound on the modulus of continuity: if
$M(\delta,n)$ dominates the increment
$|\nu_n(\psi_{\hat\theta_n})-\nu_n(\psi_{\theta_0})|$ on the event
$\{|\hat\theta_n-\theta_0|\le\delta\}$, satisfies
$\Prob(M(\delta,n)>\gamma)\le J(\delta)/\gamma$ for every $\gamma>0$ and all
large $n$, and $J(\delta)$ can be made arbitrarily small by choice of
$\delta>0$, then (c) holds for any
consistent $\hat\theta_n$; the proof is a split of the failure event. The tail
condition is what Markov's inequality gives from a bound
$\E\,M(\delta,n)\le J(\delta)$ for a nonnegative measurable $M$; that step is
not part of the formal development. The condition has the shape of the
entropy integral (chaining) bounds of \citet{sonoda2026}, although the
composition with their development has not yet been carried out
(Section~\ref{sec:disc}).

\section{Bounds for finite samples as ideal membership}\label{sec:rates}

The ring also organizes the interface between asymptotics and the
risk bounds for finite samples of statistical learning theory. Such bounds
have the common shape: for every $\delta\in(0,1)$, with probability at least
$1-\delta$, $|X_n|\le C(\delta)R_n$. Required for all $n$ beyond some
$N(\delta)$, this is the definition of membership in the rate class $\OP(R)$
used in the formal development, for a deterministic rate $R_n\ge0$; when
$R_n>0$ for all $n$ it says exactly that $X/R\in A$, that is, $X$ lies in the
principal ideal $\OP(R)$ of Section~\ref{sec:ring} (for $R\in A$). This
elementary identification is not itself formalized; the composition rules below
are proved directly for the definition by tail bounds. Composition
of bounds then stops being bespoke $\varepsilon$--$\delta$ work: for
nonnegative rates,
\[
\OP(R)+\OP(S)\subseteq\OP(R+S),\qquad
\OP(R)\cdot\OP(S)\subseteq\OP(RS),\qquad
R_n\to0\ \Rightarrow\ \OP(R)\subseteq \oP(1),
\]
each proved once, by the same union bound. As an illustration with current
interest we record the product rate phenomenon of double machine learning
\citep{chernozhukov2018}.

\begin{proposition}\label{prop:dml}
Let $E^{(1)}\in\OP(R^{(1)})$ and $E^{(2)}\in\OP(R^{(2)})$ be two sequences
of nuisance errors, with nonnegative rates, and suppose a bias term $B$ satisfies
$|B_n|\le|E^{(1)}_n|\,|E^{(2)}_n|$ for all $n$. If
$\sqrt n\,R^{(1)}_nR^{(2)}_n\to0$, then $\sqrt n\,B_n\in\oP(1)$. In particular,
for polynomial rates $R^{(i)}_n=n^{-\alpha_i}$ it suffices that
$\alpha_1+\alpha_2>1/2$, which neither rate need satisfy alone.
\end{proposition}

The proof is three applications of the displayed containments; in the formal
development it is a dozen lines. The point is not that
Proposition~\ref{prop:dml} is new but that its proof
obligation is \emph{visible}: what must be checked is membership and a limit,
and nothing else.
The product form of the bias is classical in semiparametric theory. For
doubly robust functionals, the bias of the first order estimator is the
expectation of a product of the errors in the two nuisance functions
\citep[Lemma~3.3]{robins2008}, and a second order remainder of this form, required
to be $\oP(n^{-1/2})$, governs targeted maximum likelihood estimation. There the highly
adaptive lasso, which converges faster than $n^{-1/4}$
\citep[Chapter~6]{vanderLaanRose2018}, meets the polynomial condition of
Proposition~\ref{prop:dml}.

\section{Discussion}\label{sec:disc}

Machine verification of statistics is young but moving quickly.
On the side of finite samples, \citet{sonoda2026} formalize Rademacher complexity,
McDiarmid's inequality and a Dudley entropy integral, and \citet{zhang2026}
formalize Gaussian concentration and sharp rates for sparse least squares; both
lines are now collected in the StatsMLlib library \citep{statsmllib2026}. On the
asymptotic side, \citet{wei2026} formalize local asymptotic normality, the
H\'ajek--Le~Cam convolution theorem and semiparametric efficiency; their
development first took asymptotic linearity of Z-estimators as a hypothesis
field and now also derives it from Donsker and smoothness conditions. The
Stat-Lean library \citep{statlean2026}, which hosts a version of that
development, also proves asymptotic linearity of classical Z-estimators under
the conditions of twice differentiability of \citet[Theorem~5.41]{vdV1998}, with the
$\sqrt n$-rate obtained from the expansion itself rather than assumed, by the
same device as Lemma~\ref{lem:rate}. Stochastic order symbols, with their
closure rules, are defined in at least two of these libraries
\citep{statlean4,statlean2026}.

Against this background the contribution of the present note is narrower than
a first formal $\OP/\oP$ calculus or a first theorem on
M-estimators, and we state it as such. It is, first, the algebraic reading: in
none of the libraries we inspected are the order symbols organized as a
subring, an ideal and a quotient, and it is that organization which reduces the
calculus to closure, identifies the step at which a remainder is declared
negligible with the single inclusion $A\cdot I\subseteq I$, and presents
rates for finite samples as principal ideals. Second, it is a precise account of a
step omitted in a standard source, together with a proof checked by machine that
supplies it under the conditions on the score and on equicontinuity of Lemma~10.2.1,
which require no second derivative of the score and work from the score
equation rather than from a minimization argument, and so cover nonsmooth
scores such as Huber's. Third, a
version for triangular arrays of Theorem~\ref{thm:main} states its conclusion, for a
scalar parameter, in the format of the predicate for asymptotic linearity used by
\citet{wei2026} as restated in our repository; checking types against their
declarations awaits a common version of the underlying libraries.

Formal verification added an explicit list of the obligations that the
proof incurs. \citet{coretto2026} reports a finding of the same kind in the
standard proof of asymptotic normality of the maximum likelihood estimator, a
law of large numbers invoked at a random parameter value, and describes it, as
we do here, as a finding about a step rather than about a theorem. It is also
instructive to compare
with \citet{sonoda2026}, who describe their principal mathematical contribution
as making explicit the \emph{measurability} conditions that arguments in
empirical process theory habitually leave implicit. Our experience is the same sentence with
\emph{asymptotic remainders} in place of \emph{measurability}. The two
omissions are complementary for a reason: the statistical tradition has pressed
hard on rates and remainders while treating measurability as a technicality,
whereas the fields that inherited its proof style (much of machine learning
theory among them) tend to the reverse. A proof assistant declines both kinds
of silence, and so recovers whichever kind a given literature was in the habit
of keeping.

Limitations should be stated plainly. The development is scalar in the
parameter; the vector case makes tight sequences a module over the scalar ring,
a routine but real extension, for which Mathlib now provides the multivariate
central limit theorem. The reduction of condition (c) accepts an entropy
bound, but its composition with a formalized Dudley inequality has not been
carried out; such an inequality is now available in StatsMLlib
\citep{statsmllib2026} on a toolchain close to ours, and the composition is left for a later version. And
the alternative proof, like the
original, is asymptotic. Bounds for finite samples are treated separately, in
Section~\ref{sec:rates}, as inputs to asymptotic arguments; the M-estimator
theorem does not use them, and nothing here bears on optimality in finite
samples.

\paragraph{Reproducibility and provenance.}
All results stated here correspond to named, checked declarations at
\url{https://github.com/meixide/tightness-ring} (MIT license), at commit
\texttt{076e766}; the repository README maps each to its file. The Lean code was written with
assistance from an AI coding assistant (Claude). The author has checked the
definitions and the statements of the results reported here against the text;
the correctness of the proofs is certified by Lean's kernel, not by the
author's reading line by line. We disclose this in line with emerging community practice
\citep{zhang2026}.

\bibliographystyle{plainnat}
\bibliography{statsci-refs}
\end{document}